\PassOptionsToPackage{bboldPE, track}{macros4tex}
\documentclass[english,12pt]{article}
\def\stylebib{ext-alphabetic}

\newif\ifdraftmode
\ifdraftmode
\usepackage[T1]{fontenc}
\usepackage[utf8]{inputenc}
\usepackage{amsmath, amsthm}
\usepackage{enumitem}
\usepackage{csquotes}

\makeatletter
\theoremstyle{plain}
\newtheorem{thm}{\protect\theoremname}
\newtheorem{cor}{\protect\corollaryname}
\newtheorem{lem}{\protect\lemmaname}
\newtheorem{s-lem}[lem]{\protect\lemmaname}

\theoremstyle{definition}

\newtheorem{exmp}{\protect\examplename}
\newtheorem*{exmp*}{\protect\examplename}

\ifcsname noxcolor\endcsname
	\usepackage[serif,no-xcolor]{macros4tex}
\else
	\usepackage[serif]{macros4tex}
\fi

\usepackage[unicode=true,pdfusetitle,
	bookmarks=true,bookmarksnumbered=false,bookmarksopen=false,
	breaklinks=false,pdfborder={0 0 0},pdfborderstyle={},backref=false,colorlinks=true]
{hyperref}
\ifcsname noxcolor\endcsname
\else
	\hypersetup{
		urlcolor = URLColor,
		citecolor = CiteColor,
		linkcolor = LinkColor}
\fi

\usepackage[capitalise, noabbrev, nameinlink]{cleveref}

\crefname{thm}{Theorem}{Theorems}
\crefname{lem}{Lemma}{Lemmas}
\crefname{s-lem}{Lemma}{Lemmas}
\crefname{cor}{Corollary}{Corollaries}
\crefname{prop}{Proposition}{Propositions}
\crefname{defn}{Definition}{Definitions}
\crefname{exmp}{Example}{Examples}
\crefname{problem}{Problem}{Problems}
\crefname{figure}{Figure}{Figures}
\crefname{table}{Table}{Tables}
\crefformat{equation}{#2#1#3}

\AtBeginDocument{
	\ifcsname nobiblatex\endcsname
	\else
		\DeclareFieldFormat{titlecase:title}{\MakeSentenceCase*{#1}}
		\DeclareFieldFormat{titlecase:maintitle}{#1}
		\renewbibmacro{in:}{}
		\ifdefined\volnumdelim
			\renewcommand*{\volnumdelim}{\addcolon\space}
		\fi
	\fi
	\renewcommand*{\ref}[1]{\cref{#1}}
}

\makeatother
\usepackage[english]{babel}

\ifcsname nobiblatex\endcsname
\else
	\ifcsname stylebib\endcsname%
	\else%
		\def\stylebib{ext-numeric}
	\fi%

	\usepackage[style=\stylebib, %ext-alphabetic, 
		backend=biber, natbib=true, backref=true, giveninits=true, useprefix = true, sorting=nyt, url=false, isbn=false, eprint=true, doi=false, maxalphanames=4, minalphanames=4, minbibnames=6, maxbibnames=99, mincitenames = 3]{biblatex}

	\AtEveryBibitem{
		\ifentrytype{book}{}{% Remove publisher and editor except for books
			\clearlist{publisher}
			\clearname{editor}
		}
		\clearfield{note}
	}
	\DeclareFieldFormat{titlecase:title}{\MakeSentenceCase*{#1}}
	\renewbibmacro{in:}{}
\fi

\providecommand{\lemmaname}{Lemma}
\providecommand{\propositionname}{Proposition}
\providecommand{\corollaryname}{Corollary}
\providecommand{\theoremname}{Theorem}
\providecommand{\definitionname}{Definition}
\providecommand{\examplename}{Example}

\else
	
\fi

\usepackage{geometry}
\ifdraftmode
	\usepackage{lineno}
	\linenumbers
\fi

\tcolorboxenvironment{exmp}{breakable, 
enhanced, 
frame hidden,
capture=minipage,
colback=gray!20!white}
\tcolorboxenvironment{thm}{breakable, 
enhanced, 
frame hidden,
capture=minipage,
colback=Dandelion!40!yellow!20!white}
\tcolorboxenvironment{prop}{breakable, 
enhanced, 
frame hidden,
capture=minipage,
colback=Dandelion!40!yellow!20!white}
\tcolorboxenvironment{cor}{breakable, 
enhanced, 
frame hidden,
capture=minipage,
colback=Dandelion!40!yellow!20!white}
\tcolorboxenvironment{s-lem}{breakable, 
enhanced, 
frame hidden,
capture=minipage,
colback=Dandelion!40!yellow!20!white}

\ifdraftmode
\else
\fi

\allowdisplaybreaks

\title{On the Quenched Free Entropy\\ of Gaussian Random Matrices\thanks{The main technical ideas and the derivations in this paper were developed and carried out by the author, with one exception: the solution to the differential inequality in \ref{thm:diff-ineq-by-rho-X} was partly distilled from a derivation generated by Google's flagship large language model (LLM) under a restricted budget. For exploring the prior literature, verifying mathematical identities, and proofreading, the author relied exclusively on free-tier LLMs, which were used \emph{interactively}.}}

\usepackage{authblk}

\author{Sohail Bahmani}

\begin{document}
\maketitle
\begin{abstract}
	We derive differential inequalities for the quenched free entropy of any real symmetric random matrix $X$ that follows the Gaussian series model or, equivalently, has centered jointly Gaussian entries. These differential inequalities yield an upper bound for the quenched free entropy, which also imply upper bounds for the means of the largest eigenvalue and spectral norm of $X$. The main component in our results are certain deterministic functions that depend on the (unfolded) covariance matrix of $X$. These functions implicitly quantify the commutativity of the matrix coefficients in the Gaussian series representation of $X$ and have a closed-form uniform upper bound in terms of the specified matrix coefficients. In particular, our results imply the classic non-commutative Khintchine inequality for the spectral norm of $X$.
\end{abstract}
\section{Introduction}\label{sec:introduction}

Given $d\times d$ real symmetric matrices $A_1,\dotsc,A_n$ and independent standard Gaussian random variables $g_1,\dotsc,g_n$, realizations of the \emph{Gaussian series} random matrix model have the form
\begin{align}
    X & = \sum_{i\in [n]} g_i A_i\,, \label{eq:Gaussian-series}
\end{align}
where $[m] = \{1,2,\dotsc,m\}$ for any positive integer $m$. A central problem of interest in random matrix theory is deriving refined upper bounds for $\E\lambda_{\max}(X)$ and $\E\norm{X}$, i.e., the means of the largest eigenvalue and the spectral norm of $X$. We approach this problem by studying a closely related quantity,
\begin{align}
    f(\beta) & \defeq \E\left(\log \tr e^{\beta X}\right) \label{eq:quenched-free-ent}
\end{align}
which, borrowing from (quantum) statistical mechanics terminology, we refer to as the \emph{quenched free entropy} of $X$ at inverse temperature $\beta \ge 0$. We emphasize from the outset that $f(\beta)$ has a counterpart, namely the \emph{annealed free entropy} $\bar{f}(\beta) = \log \E \left(\tr e^{\beta X}\right)$, which is more commonly known in random matrix theory as the \emph{matrix cumulant generating function}. By Jensen's inequality, we always have $f(\beta) \le \bar{f}(\beta)$, which implies that the quenched free entropy is a tighter upper bound for $\beta \E\lambda_{\max}(X)$ than the corresponding annealed free entropy.

The classical approach to derive the desired bounds for $\E\norm{X}$ relies on the \emph{moment method} through the \emph{non-commutative Khintchine} (NCK) inequality of \citet{LP91, Lus86}. The probabilistic form of the NCK inequality (see, e.g., \cite[Proposition 2.3]{Tro18}) considers the Gaussian series model \eqref{eq:Gaussian-series} or the analogous \emph{Rademacher series} model, and states that for every integer $p\ge 1$ we have\footnote{While we exclusively work with real matrices in this paper, the NCK inequality applies more generally to self-adjoint matrices.}
\[
    \norm{\Sigma_X^{1/2}}_{S^{2p}} \le  \left(\E\left(\norm{X}_{S^{2p}}^{2p}\right)\right)^{1/2p}
    \le \sqrt{2p-1} \norm{\Sigma_X^{1/2}}_{S^{2p}}\,,
\]
where $\norm{\cdot}_{S^q}$ denotes the Schatten $q$-norm for $q\ge 1$ and
\begin{align*}
    \Sigma_X & = \E\left(X^2\right) = \sum_{i\in [n]} A_i^2\,.
\end{align*}
Applying the NCK inequality with $p=\lceil \log d\rceil$ yields the two-sided bound
\[
    \frac{1}{\sqrt{2}} \sigma_X \le \E\norm{X} \le \sqrt{e(1+2\log d)} \sigma_X\,,
\]
where
\begin{align}
    \sigma_X & = \norm{\E\left(X^2\right)}^{1/2} = \norm{\Sigma_X}^{1/2} = \norm{\sum_{i\in [n]} A_i^2}^{1/2}\,. \label{eq:sigma-X}
\end{align}
Using an alternative argument based on a concavity theorem due to \citet[Theorem 6]{Lie73} (see also \cite{Tro11}) to show subadditivity of the matrix cumulant generating function, \citet[Theorem 4.6.1]{Tro15} proved the upper bound with a more refined constant, namely,
\begin{align}
    \E\norm{X} & \le \sqrt{2\log(2d)}\sigma_X\,. \label{eq:NCK-op-ubound}
\end{align}
In fact, \cite[Theorem 4.6.1]{Tro15} provides an upper bound for $\E\lambda_{\max}(X)$, but one can immediately deduce \eqref{eq:NCK-op-ubound} using the ``spectrally symmetric lift'' $X\mapsto \bmx[1]{X & 0\\0 & -X}$.

The bound \eqref{eq:NCK-op-ubound} is sharp when the symmetric matrices $A_1,\dotsc,A_n$ commute, since it reduces, via \emph{simultaneous diagonalization}, to the well-known bound for the expected $\ell_\infty$-norm of centered Gaussian random vectors. However, in the non-commutative case the dimension-dependent $O(\sqrt{\log d})$ factor in \eqref{eq:NCK-op-ubound} is suboptimal. The classical example is  $d\times d$ random matrices $X$ from the \emph{Gaussian Orthogonal Ensemble}, or $\mr{GOE}(d)$ for short, for which it is known that $\E\norm{X} \le 2$ (see, e.g., \cite[Theorem II.11]{DS01}), whereas \eqref{eq:NCK-op-ubound} can merely guarantee $\E\norm{X} \le \sqrt{2\log(2d)(1+1/d)}$.

It is therefore of mathematical interest to find refinements of \eqref{eq:NCK-op-ubound} that correctly capture the effect of commutativity among the matrices $(A_i)_{i\in [n]}$. \citet{BvH16} first considered the special case where the entries on and above the diagonal of the symmetric matrix $X$ are independent centered Gaussians whose variances are arbitrary. In particular, they showed in \cite[Theorem 1.1]{BvH16} that $\E\norm{X} \lesssim \sigma + \sigma_* \sqrt{\log d}$ where $\sigma^2$ is the largest total variance in each row of $X$, $\sigma_*^2$ is the largest entrywise variance of $X$, and $\lesssim$ denotes inequality in the same direction up to an absolute constant factor. \citet{Tro18} derived a variant of the NCK inequality by introducing certain \emph{matrix alignment parameters} that quantify the commutativity among the matrices $(A_i)_{i\in[n]}$. In particular, with
\[w_X = \sup \left\{\norm{\sum_{i,j\in [n]} A_i Q_1 A_j Q_2 A_i Q_3 A_j}^{1/4}\st Q_1,Q_2, Q_3\text{ are unitary }d\times d \text{ matrices}\right\}\,,\]
denoting the matrix alignment parameter, \cite[Corollary 3.6]{Tro18} proves
\begin{align}
    \E\norm{X} & \le 3\sigma_X (2e \log d)^{1/4} + w_X \sqrt{2e\log d}\,. \label{eq:mx-alignment-bound}
\end{align}
The bound \eqref{eq:mx-alignment-bound} is an improvement over \eqref{eq:NCK-op-ubound} as $\sigma_X$ is multiplied by a smaller factor, and $w_X\le \sigma_X$ is also established in \cite[Proposition 3.2]{Tro18}. However, the matrix alignment parameter $w_X$ is in general not easy to evaluate. Even for a tractable $w_X$, the bound \eqref{eq:mx-alignment-bound} might still suffer from spurious dimension-dependent terms, as is the case with $\mr{GOE}(d)$ matrices.

\citet{BBvH23} derived another refinement of the NCK inequality by using the \emph{weak asymptotic freeness property} \cite{Voi91} to adapt the moment method into a new framework that characterizes $\E\norm{X}$ more precisely for a broad set of matrices $(A_i)_{i\in [n]}$. The main term in their result is the operator norm of the operator
\begin{align*}
    X_{\mr{free}} & = \sum_{i\in [n]} A_i \otimes s_i\,,
\end{align*}
in which $s_1,\dotsc,s_n$ are infinite-dimensional operators forming a free semicircular family. In particular, using the moment method and the weak asymptotic freeness property, combined with an interpolation argument, it is shown in \cite[Theorem 1.2]{BBvH23} that
\begin{align}
    \E\norm{X} & \le \norm{X_{\mr{free}}} + C \upsilon_X^{1/2}\sigma_X^{1/2}(\log d)^{3/4}\,, \label{eq:BBvH}
\end{align}
where $C>0$ is an absolute constant and
\begin{align*}
    \upsilon_X & = \sup_{W\st \norm{W}_F \le 1} \left(\E\left(\inp{X,W}^2\right)\right)^{1/2} = \sup_{W\st \norm{W}_F \le 1} \left(\sum_{i\in [n]}\inp{A_i,W}^2\right)^{1/2}\,.
\end{align*}
A two-sided version of \eqref{eq:BBvH} is also derived in \cite[Theorem 1.1]{BCSvH25}, which states
\begin{align*}
    \left|\E\norm{X} - \norm{X_{\mr{free}}}\right| & \lesssim \upsilon_X^{1/2}\sigma_X^{1/2}(\log d)^{3/4}\,.
\end{align*}
Up to a factor of at most $2$, $\norm{X_{\mr{free}}}$ is equivalent to $\sigma_X$ \cite{Pis03} (see \cite[Lemma 2.5]{BBvH23}). Nevertheless, a remarkable feature of \eqref{eq:BBvH} is that $\norm{X_\mr{free}}$ can be calculated explicitly via Lehner's variational formula \cite[Corollary 1.5]{Leh99} (see \cite[Lemma 2.4]{BBvH23}) as
\begin{align*}
    \norm{X_{\mr{free}}} & = \inf_{Z\succ 0} \lambda_{\max}\left(Z^{-1} + \sum_{i\in [n]}A_i Z A_i\right)\,.
\end{align*}
Clearly, for \eqref{eq:BBvH} to be sharper than \eqref{eq:NCK-op-ubound}, we must have $\sigma_X/\upsilon_X\gg \log^{1/2}(d)$; the stricter requirement $\sigma_X/\upsilon_X\gtrsim \log^{3/2}(d)$ eliminates the spurious dimension-dependent factors entirely. However, these conditions on $\sigma_X/\upsilon_X$ do not hold in general; $\upsilon_X$ can be much larger than $\sigma_X$, leading to highly suboptimal dimension dependence in \eqref{eq:BBvH}. For example, if $\inp{A_i,A_j} = 0$ for all distinct $i,j\in [n]$, then it is straightforward to show that $\upsilon_X = \max_{i\in[n]} \norm{A_i}_\F$, which can be as large as $O(\sqrt{d})\sigma_X$. More explicitly, for $n=1$ and $A_1 = I_d$, we have $\upsilon_X = \sqrt{d}$ whereas $\sigma_X = 1$. Here and throughout, for any $m\in \N$, $I_m$ denotes the $m\times m$ identity matrix.

More recently, using a purely operator-algebraic argument, \citet{BKN+26} have shown that
\begin{align*}
    \E\norm{X} & \le 2\sigma_X + 6 \kappa_X \sqrt{\log d}\,,
\end{align*} 
where $\kappa_X = \lambda_{\max}\left(\bmx{A_j A_i}_{(i,j)\in [n]^2}\right)$ is the quantity that captures the commutativity of the matrices $(A_i)_{i\in [n]}$. This bound significantly improves the dimension-dependent term of \eqref{eq:BBvH} since $\kappa_X\le \min\{\sigma_X,\, \upsilon_X\}$ (see \cite[Proposition 1.3]{BKN+26}) and the logarithmic term has exponent $1/2< 3/4$. In particular, unlike \eqref{eq:BBvH}, it provides non-vacuous bounds even if $\upsilon_X$ grows with $d$.  

In \ref{thm:diff-ineq-by-arc-rho-X,thm:diff-ineq-by-rho-X} below we derive upper bounds for the quenched free entropy of $X$. As shown in \ref{cor:NCK-op}, such results imply upper bounds for $\E\lambda_{\max}(X)$ and $\E\norm{X}$. The bound provided by \ref{cor:NCK-op}, up to a constant factor of at most $\sqrt{2}$, is uniformly better than \eqref{eq:NCK-op-ubound} without imposing any further constraints on the matrices $(A_i)_{i \in [n]}$. In fact, as mentioned after following \ref{cor:NCK-op}, starting from a less refined differential inequality for $f(\beta)$ we can recover the bound \eqref{eq:NCK-op-ubound} exactly. Our general argument relies on elementary analytic tools. In particular, it bypasses the moment method entirely, avoids sophisticated machinery (such as Lieb's concavity theorem), and does not rely on arguments from free probability or operator algebra.  

\section{Problem Setup and Preliminaries}\label{sec:preliminaries}
With $A_1,\dotsc,A_n$ being $d\times d$ real symmetric matrices, not all equal to the zero matrix, and $g_1,\dotsc,g_n\iid \mr{Normal}(0,1)$, let $X$ be a random matrix of the Gaussian series form \eqref{eq:Gaussian-series}. Similar to $\sigma_X$ defined in \eqref{eq:sigma-X}, we introduce the following quantities that are important in our analysis:
\begin{align}
    \eta_X & = \norm{\E\left(X\kron X\right)}^{1/2} = \norm{\sum_{i\in [n]} A_i \kron A_i}^{1/2}\,, \label{eq:eta-X}                                \\
    L_X    & = \sqrt{\sup_{u,v\in \S^{d-1}} \sum_{i\in [n]} (u^\T A_i v)^2} = \sup_{z\in \S^{n-1}} \norm{\sum_{i\in [n]} z_i A_i}\,, \label{eq:L-X}
\end{align}
where $\kron$ denotes the Kronecker product, and $\S^{m-1}$ is the unit Euclidean sphere in $\R^m$. We can show that $L_X\le \eta_X\le \sigma_X$ (see \ref{lem:basic-matrix-inequalities} in the appendix). We also denote the \emph{logarithmic mean} of $u,v>0$ by
\begin{align}
    \mcc{L} (u,v) & \defeq \int_0^1 u^{1-\theta} v^\theta \d \theta = \begin{cases}
                                                                          \frac{u - v}{\log(u) - \log(v)}\,, & u \ne v\,,          \\
                                                                          u\,,                               & \text{otherwise}\,.
                                                                      \end{cases}\label{eq:log-average}
\end{align}
Since $u^{1-\theta}v^\theta \le \max\{u,v\}$ for any $\theta \in [0,1]$, we always have $\mcc{L}(u,v) \le \max\{u,v\}$. Furthermore, by H\"{o}lder's inequality for nonnegative random variables $U$ and $V$ we have $\E\left(U^{1-\theta} V^\theta\right)\le \left(\E U\right)^{1-\theta}\left(\E V\right)^\theta$, which implies that $\mcc{L}(\cdot,\cdot)$ is jointly concave in its arguments. Moreover, we denote the set of $d\times d$ \emph{density} matrices by $\mc P_{d, d} = \left\{P\in \R^{d\times d}\st P\succeq 0,\,\tr P =1\right\}$ and let
\begin{align}
    \mc Q_{d \times d} & = \mr{conv}\left(\left\{\int_0^1 W^\theta\kron W^{1-\theta}\,\d\theta \st W\in \mc P_{d, d}\right\}\right)\,. \label{eq:cal-Q}
\end{align}
With
\begin{align}
    C_X & = \E\left(\vc(X)\left(\vc(X)\right)^\T\right) = \sum_{k\in [n]} \vc(A_k)\left(\vc(A_k)\right)^\T\,, \label{eq:cov-X}
\end{align}
where $\vc(\cdot)$ denotes the concatenation of the columns of its matrix argument, for any $h\ge 0$ we define
\begin{align}
    \arc{\rho}_X(h) & = \sup \left\{\sqrt{\inp{C_X,\, Q}} \st Q\in \mc{Q}_{d\times d}\,,\ -\frac{1}{d^2}\log \det\left(d Q\right) \le h\right\}\,, \label{eq:arc-rho-X}
\end{align}
and
\begin{align}
    \rho_X(h)
     & = \sup \left\{\sqrt{\inp{C_X,\,Q}}\st Q\in \mc Q_{d, d}\,,\ \log \tr(Q) \le h\right\}\,.  \label{eq:rho-X}
\end{align}

The derivations that led us to introduce the constraint set $\mc{Q}_{d\times d}$ and the functions $\arc{\rho}_X(\cdot)$ and $\rho_X(\cdot)$ involve expressions of the bilinear form $\inp{A,B}_W\defeq  \int_0^1 \tr\left(A W^\theta B W^{1-\theta}\right) \d \theta$ for symmetric matrices $A$, $B$, and the density matrix $W$. This bilinear form is called the \emph{Bogoliubov inner product}\footnote{Alternative names for this inner product include \emph{Kubo--Mori inner product} and the \emph{Duhamel two-point function}, which sometimes also follow slightly different conventions.} and is motivated by applications in quantum statistical mechanics \cite{PT93}. A remarkable property of the Bogoliubov inner product is that $\inp{A,A}_W \le \tr(A^2 W)$ with equality when $A$ and $W$ commute.

We emphasize that, as shown by \ref{lem:trace-boundedness-calQ} in the appendix, for all $Q\in \mc{Q}_{d\times d}$ we have $\tr(Q) \le d$, and thus  
\begin{align*}
    \rho_X(h) & \le \rho_X(\log d) = \sup_{Q\in \mc{Q}_{d\times d}} \sqrt{\inp{C_X,\, Q}} = \sup_{W\in \mc{P}_{d\times d}} \sqrt{\inp{C_X,\,\int_0^1 W^\theta \kron W^{1-\theta}\,\d \theta}}\,, 
\end{align*}
for all $h \ge 0$. Similarly, we have $\arc{\rho}_X(h) \le \sup_{Q\in \mc{Q}_{d\times d}} \sqrt{\inp{C_X,\, Q}}$. Consequently, we obtain the following uniform bound for $\rho_X(h)$ and $\arc{\rho}_X(h)$.
\begin{lem}[Uniform bound for $\rho_X(\cdot)$]\label{lem:rho-sigma-eta-X}
    For all $h\ge 0$ we have
    \begin{align*}
        \max\left\{\arc{\rho}_X^2(h)\,, \rho_X^2(h)\right\}& \le \mcc{L}(\sigma_X^2,\,\eta_X^2)
    \end{align*}
\end{lem}
\begin{proof}
        Let $W = \sum_{i\in [d]} \omega_i u_i u_i^\T$ be the eigendecomposition of an arbitrary $W\in \mc P_{d, d}$. With the notation $\norm{v}_M = \sqrt{v^\T M v}$ for any $M\succeq 0$, it follows from (weighted) H\"{o}lder's inequality that for any $\theta \in [0,1/2]$ we have
        \begin{align*}
            \inp{C_X,\, W^\theta \kron W^{1-\theta}} 
            & = \sum_{i,j \in [d]} \omega_i^\theta \omega_j^{1-\theta}\norm{u_i \kron u_j}_{C_X}^2 \\
            & \le \left(\sum_{i,j \in [d]} \omega_i^{1/2}\omega_j^{1/2}\norm{u_i \kron u_j}_{C_X}^2\right)^{2\theta}\left(\sum_{i,j \in [d]} \omega_j\norm{u_i \kron u_j}_{C_X}^2\right)^{1-2\theta}\,.
        \end{align*}
        Using the identity $\norm{u_i\kron u_j}_{C_X}^2 = \sum_{k\in [n]}(u_i^\T A_k u_j)^2$ and the inequalities
        \begin{align*}
            \sum_{i,j\in [d]} \omega_i^{1/2}\omega_j^{1/2}\norm{u_i \kron u_j}_{C_X}^2
            & = \tr\left(\sum_{k\in [n]} W^{1/2}A_k W^{1/2}A_k\right) \\
            & = \left(\vc(W^{1/2})\right)^\T\left(\sum_{k\in [n]} A_k \kron A_k\right)\vc(W^{1/2}) \\
            & \le \eta_X^2\,,
        \end{align*}
        and
        \begin{align*}
            \sum_{i,j\in [d]} \omega_j \norm{u_i\kron u_j}_{C_X}^2 
            & = \sum_{j\in [d]} \omega_j\left(\sum_{i\in [d]} \sum_{k \in [n]} \left(u_i^\T A_k u_j\right)^2\right) \\
            & = \sum_{j\in [d]} \omega_j u_j^\T\left(\sum_{k \in [n]} A_k^2\right)u_j\\
            & \le \sigma_X^2\,,
        \end{align*}
        as well as the identity $\inp{C_X\,,M_1 \kron M_2} = \inp{C_X\,,M_2 \kron M_1}$ for all real $d\times d$ symmetric matrices $M_1$ and $M_2$, we conclude that
        \begin{align*}
            & \int_0^1 \inp{C_X,\, W^\theta \kron W^{1-\theta}}\,\d \theta \\
            & = 2 \int_0^{1/2} \inp{C_X,\, W^\theta \kron W^{1-\theta}}\,\d \theta \\
            & = 2 \int_0^{1/2} \left(\sum_{i,j \in [d]} \omega_i^{1/2}\omega_j^{1/2}\norm{u_i \kron u_j}_{C_X}^2\right)^{2\theta}\left(\sum_{i,j \in [d]} \omega_j\norm{u_i \kron u_j}_{C_X}^2\right)^{1-2\theta}\,\d\theta \\
            & = \int_0^1 \left(\eta_X^2\right)^\theta \left(\sigma_X^2\right)^{1-\theta}\,\d\theta \\
            & = \mcc{L}(\sigma_X^2,\,\eta_X^2)\,,
        \end{align*}
        which proves the claim.
\end{proof}

\section{Main Results}\label{sec:main}
Our main results are first-order (nonlinear) differential inequalities for the quenched free entropy \eqref{eq:quenched-free-ent} based on the functions \eqref{eq:arc-rho-X} and \eqref{eq:rho-X}. Solving these differential inequalities, we obtain upper bounds for $f(\beta)$ and consequently an upper bounds for $\E\lambda_{\max}(X)$, since for any $\beta >0$ we have
\begin{align*}
    \E \lambda_{\max}(X) & \le \frac{f(\beta)}{\beta}\,.
\end{align*}

A fundamental part of our results is the following upper bound for the derivative of the quenched free entropy that involve certain Bogoliubov inner products induced by the matrix coefficients in \eqref{eq:Gaussian-series}.
\begin{s-lem}\label{lem:df-BKM}
    Let 
    \begin{align*}
        W_\beta & = \frac{e^{\beta X}}{\tr\left(e^{\beta X}\right)}\,,
    \end{align*}
    for $X$ following the Gaussian series model \eqref{eq:Gaussian-series}. With the corresponding quenched free entropy $f(\beta)$ defined by \eqref{eq:quenched-free-ent} and $C_X$ given by \eqref{eq:cov-X}, for all $\beta\ge 0$ we have 
    \begin{align*}
        f'(\beta) & \le \beta \inp{C_X,\,\E\left(\int_0^1 W_\beta^\theta\kron W_\beta^{1-\theta}\,\d\theta\right)} \,.
    \end{align*} 
\end{s-lem}
\begin{proof}
    We have
    \begin{align*}
        f'(\beta) & = \E\left(\tr\left(X e^{\beta X}\right)/\tr\left(e^{\beta X}\right)\right)\,.
    \end{align*}
    Expanding $X$ and applying Stein's lemma (i.e., Gaussian integration by parts) yield
    \begin{align*}
        f'(\beta)
         & = \sum_{k\in [n]}\E\left( g_k \tr\left(A_k e^{\beta X}\right)/\tr\left(e^{\beta X}\right)\right)                                                                                                                                  \\
         & = \beta \sum_{k\in [n]} \E\bigg(\int_0^1\tr\left(A_k e^{\theta \beta X}A_k e^{(1-\theta)\beta X} \right)\d \theta/\tr\left(e^{\beta X}\right) - \left(\tr\left(A_k e^{\beta X}\right)/\tr\left(e^{\beta X}\right)\right)^2\bigg)  \\
         & \le \beta \E\left(\int_0^1 \tr\left(\sum_{k\in [n]} A_k W_\beta^\theta A_k W_\beta^{1-\theta} \right)\d \theta\right)                                                                                                             \\
         & = \beta \inp{C_X,\,\E\left(\int_0^1 W_\beta^\theta\kron W_\beta^{1-\theta}\,\d\theta\right)} \,,
    \end{align*}
    where the second line relies on the identity for the derivative of the matrix exponential function (see \ref{lem:matrix-exp-derivative} in the appendix), the third line follows by recalling that $\beta >0$ and dropping the subtracted nonnegative terms, and the fourth line follows from the identity $\tr\left(M_1 U^\T M_2 U\right) = \inp{\mu \mu^\T, M_1 \kron M_2}$ for $\mu = \vc(U)$ and $d\times d$ symmetric matrices $M_1,M_2$.
\end{proof}

The first main result provides a differential inequality for $f(\beta)$ in terms of \eqref{eq:arc-rho-X} as well as a corresponding upper bound for $f(\beta)$.
\begin{thm}[Differential inequality in terms of $\arc{\rho}_X(\cdot)$]\label{thm:diff-ineq-by-arc-rho-X}
    Let $f(\cdot)$ denote the quenched free entropy defined in \eqref{eq:quenched-free-ent} for the Gaussian random matrix $X$  given by \eqref{eq:Gaussian-series}. For all $\beta >0$ we have
    \begin{align*}
        f'(\beta) & \le \beta \arc{\rho}_X^2(f(\beta) - \log d)\,.
    \end{align*}
    Furthermore, with 
    \begin{alignat*}{3}
        \Gamma_X(h) & = \int_0 ^h \frac{\d s}{\arc{\rho}_X^2(s)}\,,\quad & \text{for}\ h\ge 0 \,,
    \end{alignat*}
    we have 
    \begin{align}
        f(\beta) & \le \log(d) + \Gamma_X^{-1}\left(\frac{\beta^2}{2}\right)\,. \label{eq:bound-by-Gamma-X}
    \end{align}
\end{thm}
\begin{proof}   
    Using the identity $\det\left(M_1 \kron M_2\right) = \left(\det M_1\right)^d \left(\det M_2\right)^d$, for $M_1,M_2 \in \R^{d\times d}$, with $W_\beta$ as in \ref{lem:df-BKM} we have
    \begin{align*}
        -\log \det \E\left(\int_0^1 W_\beta^\theta \kron W_\beta^{1-\theta}\,\d\theta\right) 
        & \le \E\left(\int_0^1 -\log \det \left(W_\beta^\theta \kron W_\beta^{1-\theta}\right)\,\d\theta \right) \\
        & = \E\left( - \beta d\tr(X) + d^2 \log \tr\left(e^{\beta X}\right)\right)\\
        & = d^2 f(\beta)\,,
    \end{align*}
    where the first line follows from the convexity of $-\log \det(\cdot)$ over the set of positive definite matrices and  Jensen's inequality. It follows from \ref{lem:df-BKM} and the definition \eqref{eq:arc-rho-X} that
    \begin{align*}
        f'(\beta) & \le \beta \arc{\rho}_X^2(f(\beta) - \log d)\,,
    \end{align*}
    which is equivalent to
    \begin{align*}
        \frac{\d}{\d \beta} \Gamma_X(f(\beta) - \log d) & \le \beta\,.
    \end{align*}
    Integrating with respect to $\beta$, recalling that $f(0) = \log d$, rearranging the terms, and applying $\Gamma_X^{-1}\left(\cdot\right)$ we obtain \eqref{eq:bound-by-Gamma-X}.
\end{proof}

The second main result is a differential inequality for $f(\beta)$ in terms of $\rho_X(\cdot)$ and a corresponding upper bound for $f(\beta)$ which appears to be more complicated than the result in \ref{thm:diff-ineq-by-arc-rho-X}, but is more amenable to calculations. 
\begin{thm}[Differential inequality in terms of $\rho_X(\cdot)$]\label{thm:diff-ineq-by-rho-X}
    Let $f(\cdot)$ denote the quenched free entropy defined in \eqref{eq:quenched-free-ent} for the Gaussian random matrix $X$  given by \eqref{eq:Gaussian-series}. For all $\beta >0$ we have
    \begin{align}
        f'(\beta) & \le 2\beta \rho_X^2\left(\log\left(\mcc{L}\left(d,\,e^{f(\beta) - \beta f'(\beta)}\right)\right) + 8L_X^2 \beta^2\right)\,, \label{eq:diff-ineq-by-rho-X}
    \end{align}
    where $L_X$ and $\rho_X(\cdot)$ are defined respectively by \eqref{eq:L-X} and \eqref{eq:rho-X}.
    Furthermore, for any $\beta_0> 0$ and all $\beta \in (0,\beta_0]$ we have
    \begin{align}
        f(\beta) & \le \sup_{h \in [0, \log d]} h + 2\beta\, \left(\int_h^{\log d} \rho_X^2\left(\log \left(\mcc{L}(d,e^s)\right) + 8L_X^2 \beta_0^2\right) \,\d s \right)^{1/2}\label{eq:bound-by-rho-X}
    \end{align}
\end{thm}
\begin{proof}
    With $W_\beta$ as in \ref{lem:df-BKM} we have
    \begin{align}
        \tr\left(\E\left(\int_0^1 W_\beta^\theta \kron W_\beta^{1-\theta}\,\d\theta\right)\right)
         & = \int_0^1 \E \left(\tr\left(W_\beta^\theta\right)\tr\left(W_\beta^{1-\theta}\right)\right)\,\d\theta \nonumber                                                                                      \\
         & = \int_0^1 \E \left(\frac{\tr\left(e^{\theta\beta X}\right)\tr\left(e^{(1-\theta)\beta X}\right)}{\tr\left(e^{\beta X}\right)}\right)\,\d\theta\,. \label{eq:diff-inequ-precursor}
    \end{align}
    where the first line follows from the identity $\tr\left(M_1\kron M_2\right) = \tr(M_1)\tr(M_2)$ and Tonelli's theorem. Let $A(z) = \sum_{i \in [n]} z_i A_i$ and
    \begin{align*}
        V_\theta(z)
         & = \log \tr\left(e^{\theta \beta A(z)}\right) + \log \tr\left(e^{(1-\theta)\beta A(z)}\right) - \log \tr\left(e^{\beta A(z)}\right)\,.
    \end{align*}
    By Weyl's inequality, for any $i \in [d]$, $y,z\in \R^n$ we have $\left|\lambda_i(A(z)) - \lambda_i(A(y))\right| \le \norm{A(z-y)}$ where $\lambda_i(\cdot)$ denotes the $i$th eigenvalue of its matrix argument. Therefore, for any $t\in \R$ we have $\tr\left(e^{t A(z)}\right)=\sum_{i\in [d]} e^{t \lambda_i(A(z))} \le e^{|t| \norm{A(z-y)}}\sum_{i\in [d]} e^{t \lambda_i(A(y))} =  e^{|t| \norm{A(z-y)}} \tr\left(e^{t A(y)}\right)$. Applying this inequality to $V_\theta(z)$ we have
    \begin{align*}
        V_\theta(z) & \le V_\theta(y) + 2\beta \norm{A(z-y)}\,.
    \end{align*}
    Therefore, $V_\theta(\cdot)$ has Lipschitz seminorm at most $2\beta \sup_{z\in \S^{n-1}} \norm{\sum_{i\in [n]} z_i A_i} = 2\beta L_X$. In view of \eqref{eq:diff-inequ-precursor} and the fact that $X\laweq A(G)$ for $G\sim \mr{Normal}(0,I_n)$, we can invoke the Gaussian concentration inequality (in terms of exponential moments) \cite[Theorem 5.5]{BLM13} to obtain
    \begin{align*}
         \log \tr\left(\E\left(\int_0^1 W_\beta^\theta \kron W_\beta^{1-\theta}\,\d\theta\right)\right) 
         & = \log \int_0^1 \E\left(e^{V_\theta(G)}\right) \,\d\theta \\
         & \le \log \left(\int_0^1 e^{\E\left(V_\theta(G)\right)}\,\d\theta \right)+ 2\beta^2 L_X^2 \\
         & = \log\left(\int_0^1 e^{f(\theta \beta) + f((1-\theta) \beta) }\,\d\theta\right) - f(\beta) + 2\beta^2 L_X^2 \,.\\
    \end{align*}
    Observe that the integrand is symmetric about $\theta = 1/2$. Furthermore, the convexity of $z \mapsto f(z) + f(\beta - z)$ implies that for any $\theta \in [0,1/2]$ we have 
    \begin{align*}
        f(\theta \beta) + f((1-\theta)\beta) 
        & \le 2\theta \left(f(\beta/2) + f(\beta - \beta/2)\right) + (1-2\theta) (f(0) + f(\beta)) \\
        & = 2\theta (2f(\beta/2) - f(\beta)) + (1-2\theta) f(0) + f(\beta)\,. 
    \end{align*} 
    It then follows from the bound derived above that
    \begin{align*}
        \log \tr\left(\E\left(\int_0^1 W_\beta^\theta \kron W_\beta^{1-\theta}\,\d\theta\right)\right)
        & \le \log\left(2\int_0^{1/2} e^{2\theta \left(2f(\beta/2) - f(\beta)\right) + (1-2\theta) \log d }\,\d\theta\right) + 2\beta^2 L_X^2 \\
        & = \log\left(\int_0^1 e^{\theta \left(2f(\beta/2) - f(\beta)\right) + (1-\theta) \log d }\,\d\theta\right) + 2\beta^2 L_X^2 \\
        & = \log\left(\mcc{L}(d,\,e^{2f(\beta/2) - f(\beta)})\right) + 2\beta^2 L_X^2\,.
    \end{align*}
    Because $2f(\beta/2) - f(\beta) \le f(\beta/2) - (\beta/2) f'(\beta/2)$, again due to the convexity of $f(\cdot)$, it follows that
    \begin{align*}
        \log \tr\left(\E\left(\int_0^1 W_\beta^\theta \kron W_\beta^{1-\theta}\,\d\theta\right)\right)
        & \le \log\left(\mcc{L}(d,\,e^{f(\beta/2) - (\beta/2)f'(\beta/2)})\right) + 2\beta^2 L_X^2\,.
    \end{align*}
    Then, using \ref{lem:df-BKM}, the definition of $\rho_X(\cdot)$ in \eqref{eq:rho-X}, and the facts that $\rho_X(\cdot)$ is nondecreasing and $f'(\beta/2)\le f'(\beta)$ for $\beta\ge 0$, we deduce that
    \begin{align*}
        f'(\beta/2) & \le \beta \rho_X^2\left(\log\left(\mcc{L}(d,\,e^{f(\beta/2) - \beta/2f'(\beta/2)})\right) + 2\beta^2 L_X^2\right)\,,
    \end{align*}
    which is equivalent to \eqref{eq:diff-ineq-by-rho-X} up to a rescaling of $\beta>0$.

    To prove \eqref{eq:bound-by-rho-X}, let
    \begin{align*}
        \Psi_{X,\beta_0}(h) \defeq \int_h^{\log d} \rho_X^2(\log\left(\mcc{L}\left(d,\,e^s\right)\right) + 8\beta_0^2L_X^2)\,\d s\,.
    \end{align*}
    Furthermore, since $\beta \in [0, \beta_0]$ and $\rho_X(\cdot)$ is nondecreasing,  \eqref{eq:diff-ineq-by-rho-X} implies 
    \begin{align*}
        f'(\beta) & \le 2\beta \rho_X^2 \left(\log\left(\mcc{L}(d,\,e^{f(\beta) - \beta f'(\beta)})\right) + 8\beta_0^2L_X^2\right)\,.        
    \end{align*}
    Since $\frac{\d}{\d\beta}\left(f(\beta) - \beta f'(\beta)\right) = - \beta f''(\beta)$ and $f''(\beta) \ge 0$ due to the convexity of $f(\cdot)$, it follows from the chain rule and the inequality above that
    \begin{align*}
        \frac{\d}{\d\beta} (f'(\beta))^2 
        & = 2 f''(\beta)f'(\beta) \\
        & \le 4\beta f''(\beta) \rho_X^2 \left(\log\left(\mcc{L}(d,\,e^{f(\beta) - \beta f'(\beta)})\right) + 8\beta_0^2L_X^2\right)\\
        & = 4\, \frac{\d}{\d \beta} \Psi_{X,\beta_0}(f(\beta) - \beta f'(\beta))\,.
    \end{align*}
    Integrating both sides of the inequality and using the facts that $f(0) = \log d$, $f'(0) = 0$, and $\Psi_{X, \beta_0}\left(\log d\right) = 0$, we obtain
    \begin{align*}
        \left(f'(\beta)\right)^2 & \le 4\,\Psi_{X, \beta_0}\left(f(\beta) - \beta f'(\beta)\right)\,.
    \end{align*}
    Since $f'(\beta)\ge f'(0) = 0$ for all $\beta \ge 0$, we can equivalently write
    \begin{align*}
        f'(\beta) & \le 2\,\Psi_{X, \beta_0}^{1/2}\left(f(\beta) - \beta f'(\beta)\right)\,.
    \end{align*}
    We have
    \begin{align*}
        f(\beta) 
        & = f(\beta) - \beta f'(\beta) + \beta f'(\beta) \\
        & \le f(\beta) - \beta f'(\beta) + 2\beta\, \Psi_{X, \beta_0}^{1/2}\left(f(\beta) - \beta f'(\beta)\right) \\
        & \le \sup_{h \in [0, \log d]} h + 2\beta\, \Psi_{X, \beta_0}^{1/2}(h)\,,
    \end{align*}
    where we used the fact that $f(\beta) - \beta f'(\beta)$, which equals the expected \emph{von Neumann entropy} of $W_\beta$, is nonnegative and nonincreasing over $\beta\ge 0$.
\end{proof}

The following is a simple corollary of \ref{thm:diff-ineq-by-rho-X} that provides upper bounds for $\E\lambda_{\max}(X)$ and $\E\norm{X}$ in terms of the quantities defined in \ref{sec:preliminaries}.
\begin{cor}\label{cor:NCK-op}
    Let $X$ be a Gaussian random matrix of the form \eqref{eq:Gaussian-series}. With $L_X$ and $\rho_X(\cdot)$ defined respectively by \eqref{eq:L-X} and \eqref{eq:rho-X}, we have
    \begin{align}
        \E\lambda_{\max}(X) & \le \inf_{\beta > 0} \sup_{h\in [0,\log d]} \frac{h}{\beta} + 2\left(\int_h^{\log d} \rho_X^2\left(\log\left(\mcc{L}(d,\,e^s)\right) + 8L_X^2 \beta^2\right) \d s\right)^{1/2} \label{eq:lambda-max-bound}\,.
    \end{align}
    Furthermore, with $\tilde{X} = \bmx{X & 0\\ 0 & -X}$ and $\rho_{\tilde{X}}(\cdot)$ defined analogously to \eqref{eq:rho-X}, we have
    \begin{align}
        \E\norm{X} & \le \inf_{\beta > 0} \sup_{h\in [0,\log(2d)]} \frac{h}{\beta} + 2\left(\int_h^{\log(2d)} \rho_{\tilde{X}}^2\left(\log\left(\mcc{L}(2d,\,e^s)\right) + 8L_X^2 \beta^2\right) \d s\right)^{1/2} \label{eq:op-norm-bound}\,.
    \end{align}
\end{cor}
In view of \ref{lem:rho-sigma-eta-X}, the bound \eqref{eq:lambda-max-bound} immediately implies the looser bound
\begin{align*}
    \E\lambda_{\max}(X) & \le 2 \sigma_X\sqrt{\log d}\,.
\end{align*}

We can also simplify \eqref{eq:op-norm-bound} to
\begin{align*}
    \E\norm{X} & \le 2\sigma_X \sqrt{\log(2d)}\,,
\end{align*}
which recovers \eqref{eq:NCK-op-ubound} only up to a factor of $\sqrt{2}$. However, unlike \eqref{eq:BBvH}, it does not require restricting the choices of the matrices $(A_i)_{i\in [n]}$. In fact, the spurious $\sqrt{2}$ factor can be removed altogether if we use the simple differential inequality 
\begin{align*}
    f'(\beta) &\le \beta \mcc{L}(\sigma_X^2,\eta_X^2)\,,
\end{align*} 
which is a consequence of \ref{lem:rho-sigma-eta-X} and \ref{thm:diff-ineq-by-arc-rho-X} (or simply \ref{lem:df-BKM}), to obtain
\begin{align*}
    f(\beta) & \le \log(d) + \frac{1}{2}\beta^2 \,\mcc{L}(\sigma_X^2,\eta_X^2)\,.
\end{align*}
Dividing by $\beta >0$ and minimizing both sides yield
\begin{align}
    \E\lambda_{\max}(X) \le \inf_{\beta >0} \frac{f(\beta)}{\beta} & \le \sqrt{2\log(d)\mcc{L}(\sigma_X^2,\eta_X^2)}\,. \label{eq:primitive-bound}
\end{align}
It is easy to verify that for $\tilde{X}$, the spectrally symmetric lift of $X$, we have $\sigma_{\tilde{X}}^2 = \sigma_X^2$ and  $\eta_{\tilde{X}}^2 = \eta_X^2$. Therefore, recalling that $\lambda_{\max}(\tilde{X}) = \norm{X}$, we also have 
\begin{align*}
    \E\norm{X} & \le \sqrt{2\log(d)\mcc{L}(\sigma_X^2,\eta_X^2)}\,,
\end{align*}
which is tighter than \eqref{eq:NCK-op-ubound} because $\eta_X^2 \le \sigma_X^2$ as shown by \ref{lem:basic-matrix-inequalities}. Knowing further that $\log(\sigma_X^2/\eta_X^2) \gtrsim \log d$ leads to a dimension-free bound. 

\begin{proof}[Proof of \ref{cor:NCK-op}]
    Recalling the definition of the quenched free entropy $f(\beta)$ in \eqref{eq:quenched-free-ent}, for any $\beta_0 > 0$ and $\beta \in (0, \beta_0]$, \ref{thm:diff-ineq-by-rho-X} guarantees that
    \begin{align*}
        f(\beta) & \le \sup_{h \in [0, \log d]} h + 2\beta\, \left(\int_h^{\log d} \rho_X^2\left(\log \left(\mcc{L}(d,e^s)\right) + 8L_X^2 \beta_0^2\right) \,\d s\,. \right)^{1/2}
    \end{align*} 
    Dividing both sides of the inequality by $\beta > 0$ and taking the infimum with respect to $\beta$, we obtain
    \begin{align*}
        \inf_{\beta \in (0,\beta_0]} \frac{f(\beta)}{\beta}
        & \le \inf_{\beta \in (0,\beta_0]} \sup_{h \in [0, \log d]} \frac{h}{\beta} + 2\, \Psi_{X, \beta_0}^{1/2}(h) \\
        & =  \sup_{h \in [0, \log d]} \frac{h}{\beta_0} + 2\, \Psi_{X, \beta_0}^{1/2}(h)
    \end{align*}
    Optimizing with respect to $\beta_0> 0$ and using the fact that
    \begin{align*}
        \E \lambda_{\max}(X) & \le \frac{f(\beta)}{\beta}\,,
    \end{align*}
    for all $\beta > 0$ then yield \eqref{eq:lambda-max-bound}.

    We can also reduce \eqref{eq:op-norm-bound} to \eqref{eq:lambda-max-bound} applied to the $2d \times 2d$ matrix $\tilde{X}$, i.e., the spectrally symmetrized lift of $X$, for which it is straightforward to verify that $\lambda_{\max}\left(\tilde{X} \right) = \norm{X}$ and $L_{\tilde{X}} = L_X$.
\end{proof}

We apply \ref{cor:NCK-op} to $\mr{GOE}(d)$ matrices which are among the classical examples in random matrix theory \cite[Sections 2.1.6, 2.4.1, and 2.5]{AGZ09}. The recent refinements of the NCK inequality \cite{BvH16,BBvH23,BKN+26}, as well as the standard specialized comparison arguments \cite[Theorem II.11]{DS01},  provide the sharp bound  $\E \lambda_{\max}(X) \le 2 + o_d(1)$. While our results, whose main focus is the quenched free entropy of Gaussian matrices of the general model \eqref{eq:Gaussian-series}, cannot reproduce the sharp bound for $\mr{GOE}$ matrices, they provide a bound of order $\sqrt{\log \log d}$ which is significantly better than $\sqrt{\log d}$ obtained from the standard NCK inequality. We emphasize that our analysis relies on quantities (e.g., $L_X$) that are conservative and oblivious to the law of the eigenvectors of $X$. To achieve the optimal bounds in all cases, we need a more refined differential inequality that also incorporates a suitable notion of the distance of the law of the eigenvectors of $X$ under \eqref{eq:Gaussian-series} to the Haar measure on $d\times d$ orthogonal matrices.
\begin{exmp}[$\mr{GOE}(d)$ matrices]
Let us consider the case where $X$ is a standard $\mr{GOE}(d)$ matrix which means that we can write $X = (Z+Z^\T)/\sqrt{2d}$ where $Z\in \R^{d\times d}$ has i.i.d. standard Gaussian entries. Therefore, recalling the definition \eqref{eq:cov-X}, it is straightforward to verify that
\begin{align*}
    C_X & = \frac{1}{d} \left(I_{d^2} + K_{d, d}\right)\,,
\end{align*}
where $K_{d, d}$ denotes the \emph{commutation matrix} which is a $d^2 \times d^2$ permutation matrix satisfying the identity $K_{d, d} \vc(M) = \vc(M^\T)$ for all real $d\times d$ matrices $M$. Therefore, for any $Q\in \mc{Q}_{d\times d}$ we have
\begin{align*}
    \inp{C_X,\, Q} 
    & = \frac{1}{d}\left(\tr(Q) + \tr\left(K_{d, d}Q\right)\right) \\
    & = \frac{1}{d}\left(\tr(Q) + 1\right)\,,
\end{align*}
where the second line follows from the identity $\tr\left(K_{d,d}(W^\theta \kron W^{1-\theta})\right) = \tr(W) = 1$ for all $\theta \in [0,1]$ and $W\in \mc P_{d\times d}$, and the fact that $Q$ is a convex combination of matrices of the form $\int_0^1 W^\theta \kron W^{1-\theta}\,\d\theta$ for $W\in \mc{P}_{d\times d}$. Therefore, for $h\in [0,\,\log d]$ we have 
\begin{align*}
    \rho_X ^2(h) 
    & = \sup_{Q\in \mc{Q}_{d\times d}\st \log \tr(Q) \le h} \inp{C_X,Q} \\
    & = \frac{e^h + 1}{d}\,.
\end{align*}
Furthermore, we have
\begin{align*}
    L_X^2 
    & = \sup_{u,v \in \S^{d-1}} \E\left(\left(v^\T X u\right)^2\right) \\
    & = \sup_{u,v \in \S^{d-1}} \sum_{i,j\in [d]}(u_i v_j + u_j v_i)^2/(2d) \\
    & = 2/d\,.
\end{align*}
Applying these identities to \eqref{eq:lambda-max-bound} of \ref{cor:NCK-op} yields
\begin{align*}
    \E\lambda_{\max}(X) 
    & \le \inf_{\beta >0} \sup_{h\in [0, \log d]} \frac{h}{\beta} + 2\left(\int_h^{\log d} \frac{\mcc{L}(d,\, e^s)e^{16\beta^2/d} + 1}{d}\,\d s\right)^{1/2} \\
    & \le \sup_{h\in [0, \log d]} \frac{4h}{\sqrt{d \log 2}} + 2\left(\int_h^{\log d} \frac{2\mcc{L}(d,\, e^s) + 1}{d}\,\d s\right)^{1/2} \\
    & = \sup_{h \in [0, \log d]} \frac{4h}{\sqrt{d \log 2}} + 2\left(\frac{\log(d) - h}{d} + 2 \int_0^{\log(d) - h} \frac{1-e^{-r}}{r}\,\d r\right)^{1/2} \\
    & \le \sup_{h \in [0, \log d]} \frac{4h}{\sqrt{d \log 2}} + 2\left(\frac{\log(d) - h}{d} + 2 + 2 \log(1 + \log(d) - h)\right)^{1/2} \\
    & \le  2\sqrt{2 + 2\log(1 + \log d)} + \frac{4\log d}{\sqrt{d \log 2}} + 2\sqrt{\frac{\log d}{d}}\\
    & = 2\sqrt{2 + 2\log(1 + \log d)} + o_d(1)\,,
\end{align*}
where the second line is obtained by setting $\beta = \sqrt{d\log 2}/4$, the fourth line uses the inequality $1-e^{-r} \le \min\{r,1\}$, and the fifth line follows from the subadditivity of the square root and maximizing each terms separately with respect to $h$.
\end{exmp}

\printbibliography
\appendix
\crefalias{section}{appendix}
\section*{Appendix: Supporting Lemmas}\label{apx:lemmata}
\begin{lem}\label{lem:trace-boundedness-calQ}
    Recall the definition of the set $\mc{Q}_{d\times d}$ in \eqref{eq:cal-Q}. For any $Q\in \mc {Q}_{d\times d}$ we have $\tr(Q) \le d$.
\end{lem}
\begin{proof}
    Since $\mc{Q}_{d\times d}$ is convex and $Q\mapsto \tr(Q)$ is linear, the maximum of $\tr(Q)$ over $Q\in \mc{Q}_{d\times d}$ is attained at one of the extreme points of $\mc{Q}_{d\times d}$. Therefore, using the identity $\tr\left(M_1\kron M_2\right) = \tr(M_1)\tr(M_2)$ we have
    \begin{align*}
        \sup_{Q\in \mc{Q}_{d\times d}} \tr(Q)
         & = \sup_{W\in \mc{P}_{d\times d}} \tr\left(\int_0^1 W^{\theta}\kron W^{1-\theta} \,\d\theta \right)           \\
         & = \sup_{W\in \mc{P}_{d\times d}} \int_0^1\tr\left(W^{\theta}\right) \tr\left(W^{1-\theta} \right) \,\d\theta \\
         & = \int_0^1 d^{1-\theta} d^\theta\,\d\theta                                                                   \\
         & = d \,,
    \end{align*}
    where the third line follows from the \emph{power mean inequality} applied separately with powers $1/\theta$ and $1/(1-\theta)$ respectively to the eigenvalues of $W^\theta$ and of $W^{1-\theta}$ and the fact that the resulting inequalities are tight for $W = I_d/d$.
\end{proof}

\begin{lem}\label{lem:basic-matrix-inequalities}
    Given $d\times d$ real symmetric matrices $M_1,\dotsc,M_n$ we have
    \begin{alignat}{2}
        \sup_{u,v\in \S^{d-1}}\sum_{i\in [n]} \left(u^\T M_i v\right)^2 & \le \norm{\sum_{i\in [n]} M_i \kron M_i} & \le \norm{\sum_{i\in [n]}M_i^2}\,. & \label{eq:opnorm-LX-Kron-squared}
    \end{alignat}
\end{lem}
\begin{proof}
    Since $\norm{u\kron u}_2 = \norm{u}_2^2$ and $\norm{v\kron v}_2 = \norm{v}_2^2$, we have
    \begin{align*}
        \sum_{i\in [n]} \left(u^\T M_i v\right)^2
         & = \sum_{i\in [n]} (u^\T \kron u^\T)(M_iv \kron M_iv)                    \\
         & = \sum_{i\in [n]} (u \kron u)^\T(M_i \kron M_i)(v \kron v)              \\
         & = (u \kron u)^\T\left(\sum_{i\in [n]} (M_i \kron M_i)\right)(v \kron v) \\
         & \le \norm{\sum_{i\in [n]}M_i \kron M_i}\,.
    \end{align*}
    Taking the supremum with respect to $u,v\in \S^{d-1}$ yields the leftmost inequality in \eqref{eq:opnorm-LX-Kron-squared}.
    The proof of the rightmost inequality in \eqref{eq:opnorm-LX-Kron-squared} is as follows. Using the mixed-product property of the Kronecker product we have
    \begin{align*}
        \sum_{i\in [n]} M_i \kron M_i & = \sum_{i\in [n]}(M_i \kron I_d)(I_d \kron M_i)                                                                \\
                                      & = \bmx[1.25]{M_1 \kron I_d\,,\dotsm\,, M_n \kron I_d}\bmx[1.25]{I_d \kron M_1\,,\dotsm\,, I_d \kron M_n}^\T\,.
    \end{align*}
    Therefore, we can write
    \begin{align*}
        \norm{\sum_{i\in [n]} M_i \kron M_i} & \le  \norm{\bmx[1.25]{M_1 \kron I_d\,,&\dotsm\,,& M_n \kron I_d}}\norm{\bmx[1.25]{I_d \kron M_1\,,&\dotsm\,,& I_d \kron M_n}} \\
                                             & = \norm{I_d \kron\bmx[1.25]{ M_1\,,&\dotsm\,,& M_n}}^2                                                                        \\
                                             & = \norm{\bmx[1.25]{M_1\,,&\dotsm\,,& M_n}}^2                                                                                  \\
                                             & = \norm{\bmx[1.25]{M_1\,,&\dotsm\,,& M_n}\bmx[1.25]{M_1\,,&\dotsm\,,& M_n}^\T}                                                \\
                                             & = \norm{\sum_{i \in [n]} M_i^2}\,,
    \end{align*}
    where the second line holds because the two matrices on the right-hand side of the first line are both equal to $I_d \kron\bmx[1.25]{ M_1\,,&\dotsm\,,& M_n}$ up to suitable row and column permutations, the third line holds because $\norm{I_d \kron A} = \norm{A \kron I_d} = \norm{A}$, and the fourth line uses the identity $\norm{AA^\T} = \norm{A}^2$.
\end{proof}

\begin{lem}\label{lem:matrix-exp-derivative}
    Let $z\mapsto M(z)$ be a differentiable function from the reals to the set of real symmetric matrices of fixed finite dimensions. Then
    \begin{align*}
        \frac{\d\, e^M}{\d z} & = \int_0^1 e^{\theta M} \frac{\d M}{\d z} e^{(1-\theta)M}\d \theta\,.
    \end{align*}
\end{lem}
\begin{proof}
    By Taylor expansion we have
    \begin{align*}
        \frac{\d\, e^M}{\d z} & = \frac{\d}{\d z}\left(\sum_{r=0}^\infty \frac{M^r}{r!}\right)                                                                                           \\
                              & = \sum_{r=0}^\infty \frac{1}{r!}\frac{\d}{\d z} M^r                                                                                                      \\
                              & = \sum_{k=0}^\infty \sum_{\ell=0}^\infty \frac{1}{(k+\ell+1)!}M^k \frac{\d M}{\d z} M^\ell                                                               \\
                              & = \sum_{k=0}^\infty \sum_{\ell=0}^\infty \frac{1}{k!\ell !}\left(\int_0^1 \theta^k (1-\theta)^\ell \d \theta\right)M^k \frac{\d M}{\d z} M^\ell          \\
                              & = \int_0^1 \left(\sum_{k=0}^\infty \sum_{\ell=0}^\infty \frac{1}{k!\ell !} (\theta M)^k \frac{\d M}{\d z} ((1-\theta)M)^\ell\right) \d \theta            \\
                              & = \int_0^1 \left(\sum_{k=0}^\infty \frac{1}{k!}(\theta M)^k\right)\frac{\d M}{\d z} \left(\sum_{\ell=0}^\infty \frac{1}{\ell !}((1-\theta)M)^\ell\right) \\
                              & = \int_0^1 e^{\theta M} \frac{\d M}{\d z} e^{(1-\theta)M}\d \theta\,,
    \end{align*}
    where  in the fourth line we used the identity $B(k+1,\ell+1) = \int_0^1 \theta^k (1-\theta)^\ell \d \theta = (k! \ell !)/(k+\ell+1)!$ with $B(\cdot,\cdot)$ denoting the \emph{Beta function}.
\end{proof}

\end{document}